\documentclass[10pt,a4paper]{amsart}
\numberwithin{equation}{section}
\usepackage{rotating}
\usepackage{mathrsfs}
\usepackage{amscd,amssymb,amsopn,amsmath,amsthm,graphics,amsfonts,enumerate,verbatim,calc}
\usepackage[all]{xy}
\usepackage[utf8]{inputenc}
\usepackage{color}

\usepackage[a4paper,margin=1in]{geometry}
\usepackage[utf8]{inputenc}
\usepackage{amscd,amssymb,amsopn,amsmath,amsthm,graphics,amsfonts,enumerate,verbatim,calc}
\usepackage[T1]{fontenc}
\usepackage{lmodern}
\usepackage{enumitem}
\usepackage{hyperref}
\usepackage{microtype}\usepackage{hyperref}
\usepackage{geometry}
\usepackage{enumitem}
\usepackage{booktabs}
\usepackage{tikz-cd}
\hypersetup{colorlinks=true,linkcolor=blue,citecolor=blue,urlcolor=blue}
\newtheorem{theorem}{Theorem}[section]

\newtheorem{corollary}[theorem]{Corollary}
\newtheorem{lemma}[theorem]{Lemma}

\newcommand{\Ann}{\operatorname{Ann}}

\DeclareMathOperator{\Soc}{Soc}
\newcommand{\spn}{\operatorname{span}}
\newcommand{\F}{\mathcal F}

\begin{document}
	\title[Eggert's formula]{Eggert's formula}
\author[M. Asgharzadeh and E. Mahdavi]{Mohsen Asgharzadeh and Elham Mahdavi}
\date{}

\address{M. Asgharzadeh}
\email{mohsenasgharzadeh@gmail.com}

\address{E. Mahdavi}
\email{elham.mahdavi.gh@gmail.com}	
\begin{abstract}  Let $N$ be a finite-dimensional commutative associative nilpotent algebra over  a field of characteristic $p>0$. We prove that the span of the $p$th powers  has dimension at most $\dim N/p$. 
\end{abstract}

\maketitle

\section{The result}
For a commutative associative algebra $N$ over a field $k$ of characteristic
$p>0$, write $\F(N)=\spn_k\{x^p:x\in N\}$. This is a subalgebra and equals
the image of Frobenius when $k$ is perfect. We prove Eggert's
conjecture \cite{B,E} in the following form.
\begin{theorem}\label{main}
If $N$ is finite-dimensional and nilpotent, then	$\dim_k N\ge p\dim_k\F(N).$
\end{theorem}

The motivation comes  from
\cite[Section 4.2]{AM}.  
\begin{lemma}\label{der}
For any derivation $D$ of a commutative associative algebra of characteristic
$p$ and any element $u$,
$$
(\dagger):\quad	D^{p-1}(u^{p-1}Du)=u^{p-1}D^pu-(Du)^p.
$$
Moreover, $D^p$ is a derivation.
\end{lemma}
\begin{proof}
We first prove that $D^p$ is a derivation. Recall that the	iterated Leibniz rule gives	$D^n(ab)=\sum_{i=0}^n	\binom ni D^i(a)D^{n-i}(b).$	Taking $n=p$, we obtain	$	D^p(ab)=\sum_{i=0}^p	\binom pi D^i(a)D^{p-i}(b).	$	Since the characteristic is $p$, we have	$\binom pi=0$ in $R$	$ for 0<i<p$.	It follows that $	D^p(ab)=aD^p(b)+D^p(a)b,$	and hence $D^p$ is a derivation.		We now prove the first claim. Consider the polynomial ring	$	A=\mathbb Z[X_0,X_1,X_2,\ldots]$	with the derivation determined by	$D(X_j)=X_{j+1}$.	We will first establish the desired identity in this universal	setting and then specialize to an arbitrary element $u$.	By the derivation rule,	 $D(X_0^p)=pX_0^{p-1}X_1$.	Applying $D^{p-1}$, we get	$	D^p(X_0^p)	=pD^{p-1}(X_0^{p-1}X_1).$	Thus, over $\mathbb Q[X_0,X_1,\ldots]$,	$$(\dagger_1):\quad		D^{p-1}(X_0^{p-1}X_1)		=\frac1pD^p(X_0^p).	$$	We compute $D^p(X_0^p)$ using the iterated Leibniz rule.	Since $X_0^p$ is a product of $p$ identical factors, we have	\[	D^p(X_0^p)	=	\sum_{\substack{r_1,\ldots,r_p\geq0\\			r_1+\cdots+r_p=p}}	\frac{p!}{r_1!\cdots r_p!}	X_{r_1}\cdots X_{r_p}.	\]	We now group the summands according to the multiplicities of	the integers $0,\ldots,p$ among $r_1,\ldots,r_p$. More	precisely, for each $j=0,\ldots,p$, let	$m_j=\#\{i:r_i=j\}.$	Thus, $m_j$ is the number of factors that receive exactly	$j$ derivatives. Since there are $p$ factors and altogether	$p$ derivatives, these  multiplicities satisfy	 $$(\dagger_2):\quad		\sum_{j=0}^p m_j=p,		\qquad	\sum_{j=0}^p jm_j=p.$$	Moreover, the corresponding monomial is	$	X_{r_1}\cdots X_{r_p}	=\prod_{j=0}^p X_j^{m_j}.$		Fix a tuple $(m_0,\ldots,m_p)$ satisfying	$(\dagger_2)$. The number of ordered tuples	$(r_1,\ldots,r_p)$ having these multiplicities is	the multinomial coefficient	$\frac{p!}{\prod_{j=0}^p m_j!}.$	For each such ordered tuple, the iterated Leibniz rule	contributes the coefficient $	\frac{p!}{r_1!\cdots r_p!}	=	\frac{p!}{\prod_{j=0}^p(j!)^{m_j}}.$	Notice that this coefficient is independent of the	particular ordering of the entries $r_i$.	Consequently, the total coefficient of the monomial	$\prod_{j=0}^pX_j^{m_j}$ is	$	C(m_0,\ldots,m_p)	=	\frac{p!}{\prod_{j=0}^p m_j!}	\frac{p!}{\prod_{j=0}^p(j!)^{m_j}}.	$	We have therefore obtained	$$(\dagger_3):\quad			D^p(X_0^p)		=		\sum_{\substack{m_0,\ldots,m_p\geq0,
	\sum_{j=0}^p m_j=p,				\sum_{j=0}^p jm_j=p}}
\frac{p!}{\prod_{j=0}^p m_j!}		\frac{p!}{\prod_{j=0}^p(j!)^{m_j}}
\prod_{j=0}^p X_j^{m_j}.$$	Combining $(\dagger_1)$ and $(\dagger_3)$,	we see that the coefficient of	$\prod_{j=0}^pX_j^{m_j}$ in	$D^{p-1}(X_0^{p-1}X_1)$ is	$	C(m_0,\ldots,m_p)	=	 {(p!(p-1)!)}/	{\displaystyle		\prod_{j=0}^p m_j!		\prod_{j=0}^p(j!)^{m_j}}.	$	We now determine these coefficients modulo $p$.	The numerator $p!(p-1)!$ has $p$-adic valuation exactly	one. The denominator is divisible by $p$ only if either	$m_p>0$ or $m_j=p$ for some $j$.	Indeed, the factors $m_j!$ are divisible by $p$ precisely	when $m_j=p$, since $0\leq m_j\leq p$. Similarly,	among the factorials $j!$, only $p!$ is divisible by $p$.	The constraints $(\dagger_2)$ show that these	possibilities are very restrictive.	If $m_p>0$, then the second constraint forces	$m_p=1$ and $m_j=0$ for every $j>0$, $j\neq p$.	The first constraint then gives $m_0=p-1$. Thus	$(m_0,m_1,\ldots,m_p)=(p-1,0,\ldots,0,1).$	For this tuple, the coefficient is	$(p-1,0,\ldots,0,1)	=	\frac{p!(p-1)!}{(p-1)!\,p!}=1.$	The corresponding monomial is $X_0^{p-1}X_p$.	On the other hand, suppose that $m_j=p$ for some $j$.	The first constraint implies that all the other	$m_i$ vanish. The second constraint then gives	$jp=p$, so $j=1$. Hence	$(m_0,m_1,\ldots,m_p)=(0,p,0,\ldots,0).$	In this case, the coefficient is	\[	C(0,p,0,\ldots,0)	=\frac{p!(p-1)!}{p!}	=(p-1)!	\equiv -1\pmod p,	\]	where the last equality follows from Wilson's theorem.	The corresponding monomial is $X_1^p$.		For every other admissible tuple, neither of the above	possibilities occurs. Therefore the denominator of	$C(m_0,\ldots,m_p)$ is not divisible by $p$, whereas	its numerator is divisible by $p$. Hence all these	coefficients vanish modulo $p$.		We conclude that	\[	D^{p-1}(X_0^{p-1}X_1)	\equiv X_0^{p-1}X_p-X_1^p	\pmod p.	\]	Finally, let $R$ be any commutative associative algebra	of characteristic $p$, let $D$ be a derivation of $R$,	and let $u\in R$. Substituting $X_j\longmapsto D^ju$	in the universal polynomial identity gives	\[	D^{p-1}(u^{p-1}Du)	=u^{p-1}D^pu-(Du)^p,	\]	as desired.	If $R$ is not necessarily unital, we pass to its	unitization over $\mathbb F_p$, extending $D$ by $	D(c+a)=D(a)$ for $ c\in\mathbb F_p,\ a\in R.	$	The identity in the unitization restricts to the	desired identity in $R$.
\end{proof}

Let $e_1,\ldots,e_n$ be a basis of $N$. Let
$K:=k(t_1,\ldots,t_n),A:=K\otimes_k N$, 
$u:=\sum_{i=1}^n t_ie_i,$  and $s:=u^p,$
where the $t_i$ are algebraically independent. Write $T$ for multiplication
by $u$ on $A$, and set $B:=\F(A)$ and $S:=\Soc(A):=\{a\in A:aA=0\}$.
Unless otherwise specified, dimensions are over $K$. As
$(\sum_i a_i e_i)^p=\sum_i a_i^p e_i^p$, we have $B=K\otimes_k\F(N)$.
In particular $\dim B=\dim_k\F(N)$, even though $K$ is imperfect.

For $x=\sum_i a_i e_i\in A$, let $D_x:=\sum_i a_i\partial/\partial t_i$ act on
$A$ by differentiating coefficients. Thus $D_xu=x$. The coefficients $a_i$
may themselves be rational functions. Let
$Z:=\{z\in A:z^p\in S\}.$
This $K$-subspace is stable under every $D_x$. Indeed, clear denominators
and write $fz=\sum_\alpha t^\alpha z_\alpha$ with $0\ne f\in k[t_1,\ldots,t_n]$
and $z_\alpha\in N$. If $z\in Z$, then for each $i$,
$0=(fz)^p e_i=\sum_\alpha t^{p\alpha}z_\alpha^p e_i.$
The monomials are distinct, so $z_\alpha^p N=0$ for every $\alpha$. Hence
$Z$ is spanned over $K$ by constant vectors, as asserted.

\begin{lemma}\label{ker}
One has $\ker T^{p-2}\subseteq\{x:x^p=0\}$ and
$\ker T^{p-1}\subseteq Z$, where $T^0$ is the identity.
\end{lemma}
\begin{proof}
Write $D=D_x$ and $y=D^pu$. If $T^{p-2}x=0$, then	$D(u^{p-1})=(p-1)T^{p-2}x=0$. Applying $D^{p-1}$ and using that $D^p$ is a	derivation gives $(p-1)T^{p-2}y=0$. Thus $T^{p-1}x=T^{p-1}y=0$, and	{Lemma} \ref{der}$(\dagger)$ yields $x^p=0$.
Now suppose $T^{p-1}x=0$. By $(\dagger)$, $x^p=u^{p-1}y$. Since	$sx=0$ and $Ds=0$, applying $D^{p-1}$ to $sx=0$ gives $sy=0$.	Consequently $ux^p=0$. Differentiating this equality with respect to each	$t_i$ gives $e_ix^p=0$, so $x^p\in S$.
\end{proof}

Set
$d:=\dim(B/sB), E:=B\cap S\cap sA$ and $ e:=\dim\bigl(E/(E\cap sB)\bigr).$
Here $sB\subseteq B$ since $s\in B$. For $0\le j<p$, let
$h_j:=\dim(T^j A/T^{j+1}A)$.

\begin{lemma}\label{counts}
One has $h_j\ge d$ for $0\le j\le p-2$ and $h_{p-1}\ge d-e$.
\end{lemma}
\begin{proof}	We will use the following elementary count. If $V\subseteq A$ and	$W\subseteq B$ are subspaces and $v^p\in W$ for all $v\in V$, then
$$	(\ast):\quad	\dim(A/V)\ge\dim(B/W).
$$	Indeed, choose representatives $a_1,\ldots,a_m$ of a basis of $A/V$. For $a=v+\sum_i c_ia_i$ with $v\in V$ and $c_i\in K$,
\[
a^p+W=\sum_i c_i^p(a_i^p+W).
\]
Since the classes of all $p$th powers span $B/W$, the $m$ displayed generators span it. This proves $(\ast)$.
The surjection $\varphi_j:A\to T^jA/T^{j+1}A$ given by $a\mapsto T^ja+T^{j+1}A$ satisfies
\begin{align*}
	a\in\ker\varphi_j
	&\iff T^ja\in T^{j+1}A\\
	&\iff \exists b\in A:\ T^j(a-ub)=0\\
	&\iff a\in uA+\ker T^j.
\end{align*}
For $j\le p-2$, Lemma~\ref{ker} implies that $x^p=0$ for $x\in\ker T^j$. Hence $(ub+x)^p=sb^p\in sB$. Applying $(\ast)$ gives
\[
h_j=\dim(A/(uA+\ker T^j))\ge\dim(B/sB)=d.
\] For	$j\le p-2$ all its kernel elements have $p$th powers in $sB$ by	Lemma~\ref{ker}. This gives $h_j\ge d$ by $(\ast)$.
For the last quotient write $U:=T^{p-1}$. We first establish
$$(+):\quad
\dim\bigl((UZ+sA)/sA\bigr)\ge
\dim\bigl((\F(Z)+sA)/sA\bigr),
$$
where $C:=\F(Z):=\spn_K\{z^p:z\in Z\}$.	Set $L:=UZ+sA$ and	$	M:=sA+\spn_K\{z^p:z\in Z,\ z^p\in L\}.	$	Then $sA\subseteq M\subseteq L$ and $M\subseteq C+sA$. Every $D_x$ preserves $M$: for $a\in A$ and $c\in K$,
\[
D_x(sa)=sD_x(a)\in sA,\qquad D_x(cz^p)=D_x(c)z^p.
\]
In particular, no stability assumption on $L$ is needed.
The map $\psi:Z\to L/M$ given by $z\mapsto Uz+M$ is a surjective $K$-linear map, since $sA\subseteq M$. Let $H:=\ker\psi=\{z\in Z:Uz\in M\}$. For $z\in H$, take $D=D_z$. By {Lemma} \ref{der}$(\dagger)$,
\[
z^p=UD^{p-1}z-D^{p-1}(Uz)\in UZ+M=L,
\]
where $Z =\{z\in A:z^p\in S\} $
is $K$-subspace is stable under every $D_x$,  and stability of $M$ give the two inclusions. Since $z\in Z$ and $z^p\in L$, the definition of $M$ now gives $z^p\in M$.
Choose representatives $z_1,\ldots,z_m$ of a basis of $Z/H$. For any $z=h+\sum_i c_iz_i\in Z$,
$z^p+M=\sum_i c_i^p(z_i^p+M).$
Thus $(C+M)/M$ is spanned by $m$ elements, and
$\dim(L/M)=\dim(Z/H)\ge\dim((C+M)/M).$
As $C+M=C+sA$, adding $\dim(M/sA)$ gives
\begin{align*}
	\dim(L/sA)&=\dim(L/M)+\dim(M/sA)\\
	&\ge\dim((C+sA)/M)+\dim(M/sA)\\
	&=\dim((C+sA)/sA),
\end{align*}
proving (+).
By Lemma~\ref{ker}, $\ker U\subseteq Z$, and $sA=U(uA)$. Consequently
$U$ induces an isomorphism $A/(Z+uA)\simeq UA/L$. Since the $p$th powers
of $Z+uA$ lie in $\F(Z)+sB$, $(\ast)$ gives	$\dim(UA/L)\ge\dim\bigl(B/(\F(Z)+sB)\bigr).$
Adding (+) and using $\F(Z)\subseteq B\cap S$, we obtain	\begin{align*}		h_{p-1}		&\ge \dim\bigl(B/(\F(Z)+sB)\bigr)		+\dim\bigl(\F(Z)/(\F(Z)\cap sA)\bigr)\\		&=d-\dim\bigl((\F(Z)\cap sA)/(\F(Z)\cap sB)\bigr)\ge d-e.	\end{align*}	The last inequality uses the injection of the indicated quotient into	$E/(E\cap sB)$ induced by inclusion.
\end{proof}
 
\begin{proof}[Proof of Theorem~\ref{main}]	We induct on $n$ simultaneously over all fields of characteristic $p$. The case $n=0$ is clear. Use the preceding notation and put $r=\dim B$. Since $T^pA=sA$, Lemma~\ref{counts} gives
$$(+,+):\quad
n-\dim sA=\sum_{j=0}^{p-1}h_j\ge (p-1)d+d-e=pd-e.
$$
Let $I=\Ann_A(s)=\{a\in A:sa=0\}$. This is an ideal: if $a\in I$ and $b\in A$, then $s(ab)=(sa)b=0$. Put $Q=A/I$. The map
\[
\theta:Q\longrightarrow sA,\qquad a+I\longmapsto sa
\]
is well-defined, surjective and injective by the definition of $I$. It is a vector space isomorphism, not necessarily an algebra isomorphism. We have
\begin{align*}
	\theta(\F(Q)) =\spn_K\{\theta((a+I)^p):a\in A\} =\spn_K\{sa^p:a\in A\}=sB.
\end{align*}
In particular, $\dim\F(Q)=\dim sB=r-d$.
Let $H:=\theta^{-1}(E)$. If $a+I\in H$, then $sa\in S$, and for every $b\in A$,
\[
s(ab)=(sa)b=0,\qquad (a+I)(b+I)=0.
\]
Thus $H\subseteq\Soc(Q)$. Choose a basis of $H\cap\F(Q)$ and extend it to a basis of $H$. Let $J$ be the span of the additional basis vectors. Then
$
H=(H\cap\F(Q))\oplus J$ and $ J\cap\F(Q)=0.
$
Since $J\subseteq\Soc(Q)$, we have $QJ=0$ and $J$ is an ideal. Also $\theta(H\cap\F(Q))=E\cap sB$, so
\[
\dim J=\dim H-\dim(H\cap\F(Q))=\dim E-\dim(E\cap sB)=e.
\]
For the quotient map $\pi:Q\to Q/J$,
\[
\pi(\F(Q))=\F(Q/J),\qquad
\ker(\pi|_{\F(Q)})=J\cap\F(Q)=0.
\]
Thus the restriction is a vector space isomorphism, and the exact sequence $0\to J\to Q\to Q/J\to0$ gives
\[
\dim(Q/J)=\dim sA-e,\qquad \dim\F(Q/J)=r-d.
\]
The algebra $Q/J$ is finite-dimensional, commutative, associative and nilpotent over $K$, being a quotient of $A$. Multiplication by $s$ is nilpotent, so for $n>0$ it is not surjective. Therefore
$
\dim(Q/J)\le\dim sA<n.
$
The simultaneous induction hypothesis applies over $K$ and yields
$$(\ast,\ast):\quad
\dim sA\ge p(r-d)+e.
$$
Adding (+,+) and $(\ast,\ast)$ yields $n\ge pr$, as required.
\end{proof}

\begin{corollary}
For every $q=p^a$ with $a\ge1$ one has
$\dim_k N\ge q\dim_k\spn_k\{x^q:x\in N\}$.
\end{corollary}
\begin{proof}	Apply Theorem~\ref{main} successively to $N,\F(N),\ldots,\F^{a-1}(N)$.	Additivity of Frobenius gives $\F^a(N)=\spn_k\{x^q:x\in N\}$.
\end{proof}

\end{document}